\documentclass[12pt]{article}
\usepackage{a4wide}
\usepackage{amsmath,amsfonts,amssymb}
\usepackage{amsthm}
\usepackage{graphicx}

\usepackage{xcolor}

\usepackage{hyperref}
\usepackage{breakurl}
\usepackage{multicol}

\definecolor{modra3}{rgb}{.1,.0,.4}
\hypersetup{colorlinks=true, linkcolor=modra3, urlcolor=modra3, citecolor=modra3, pdfpagemode=UseNone, pdfstartview=} 

\usepackage{orcidlink}

\if10     
\usepackage[mathlines]{lineno}
\newcommand*\patchAmsMathEnvironmentForLineno[1]{%
  \expandafter\let\csname old#1\expandafter\endcsname\csname #1\endcsname
  \expandafter\let\csname oldend#1\expandafter\endcsname\csname end#1\endcsname
  \renewenvironment{#1}%
     {\linenomath\csname old#1\endcsname}%
     {\csname oldend#1\endcsname\endlinenomath}}%
\newcommand*\patchBothAmsMathEnvironmentsForLineno[1]{%
  \patchAmsMathEnvironmentForLineno{#1}%
  \patchAmsMathEnvironmentForLineno{#1*}}%
\AtBeginDocument{%
\patchBothAmsMathEnvironmentsForLineno{equation}%
\patchBothAmsMathEnvironmentsForLineno{align}%
\patchBothAmsMathEnvironmentsForLineno{flalign}%
\patchBothAmsMathEnvironmentsForLineno{alignat}%
\patchBothAmsMathEnvironmentsForLineno{gather}%
\patchBothAmsMathEnvironmentsForLineno{multline}%
}
\linenumbers
\fi

\makeatletter
\newcommand{\overleftrightsmallarrow}{\mathpalette{\overarrowsmall@\leftrightarrowfill@}}
\newcommand{\overrightsmallarrow}{\mathpalette{\overarrowsmall@\rightarrowfill@}}
\newcommand{\overleftsmallarrow}{\mathpalette{\overarrowsmall@\leftarrowfill@}}
\newcommand{\overarrowsmall@}[3]{%
  \vbox{%
    \ialign{%
      ##\crcr
      #1{\smaller@style{#2}}\crcr
      \noalign{\nointerlineskip}%
      $\m@th\hfil#2#3\hfil$\crcr
    }%
  }%
}
\def\smaller@style#1{%
  \ifx#1\displaystyle\scriptstyle\else
    \ifx#1\textstyle\scriptstyle\else
      \scriptscriptstyle
    \fi
  \fi
}
\makeatother

\newcommand{\conv}[1]{\ensuremath{\mathrm{conv}(#1)}}

\newcommand{\slope}[1]{\ensuremath{\theta(#1)}}

\newtheorem{theorem}{Theorem}        
\newtheorem{proposition}[theorem]{Proposition}            
\newtheorem{lemma}[theorem]{Lemma}
\newtheorem{corollary}[theorem]{Corollary}
\newtheorem{observation}[theorem]{Observation}

\theoremstyle{definition}
\newtheorem{definition}[theorem]{Definition}

\theoremstyle{remark}

\begin{document}

\title{Sweeping and shelling sequences of point sets
} 

\author{
Jan Kyn\v{c}l\footnote{Department of Applied Mathematics, Charles University, Faculty of Mathematics and Physics, Malostransk\'e n\'am.~25, 118 00~ Praha 1, Czech Republic; \texttt{\{kyncl,soukup\}@kam.mff.cuni.cz}. Supported by project 23-04949X of the Czech Science Foundation (GA\v{C}R) and by the grant SVV--2025--260822.  
}\ \,\orcidlink{0000-0003-4908-4703} 
\and 
Jan Soukup\footnotemark[1]\ \,\orcidlink{0000-0002-5039-3872}
} 

\date{}
\maketitle

\begin{abstract}
Let $P$ be a set of $n$ points in general position in the plane.
A \emph{sweeping sequence} of $P$ is a permutation of the points of $P$ obtained by a continuous movement of a line that starts with all points of $P$ in the same halfplane, and during the movement the line meets each point of $P$ exactly once. A \emph{shelling sequence} of $P$ is a permutation $(p_1, p_2, \dots, p_n)$ of the points of $P$ such that for every $i,j$ with $1\le i<j\le n$, the points $p_i$ and $p_j$ are on the boundary of the convex hull of the set $\{p_i, p_{i+1}, \dots, p_j\}$. Clearly, every sweeping sequence is also a shelling sequence. The number of sweeping sequences of $P$ is closely related to the number of ways of adding a pseudoline to an arrangement of lines dual to $P$. Clearly, any set of $n$ points in convex position has exactly $n!$ shelling sequences and $n\cdot 2^{n-2}$ sweeping sequences, and any set of $n$ points in general position has at least $n^2-n$ sweeping sequences obtained by affine projections. We construct a set of $n$ points in general position in the plane with at most $2^{O(\log^2 n)}$ shelling (and therefore sweeping) sequences. 
\end{abstract}



\section{Introduction}
\label{section_intro}
Let $P$ be a set of $n$ points in general position in the plane. A \emph{sweep} of $P$ is a process where we continuously move a \emph{sweeping line} $l$ in the plane by translations and rotations such that the starting and ending positions of $l$ are disjoint from the convex hull of $P$ and every point of $P$ is crossed exactly once by $l$ during the process. 

A \emph{sweeping sequence} of $P$ is a permutation $(p_1, \dots, p_n)$ of $P$ such that there exists a~sweep of $P$ in which the sweeping line crosses the points of $P$ in the order $p_1, \dots, p_n$. Note that the reverse of a sweeping sequence is again a sweeping sequence. 

A \emph{shelling sequence} of $P$ is a permutation $(p_1, p_2, \dots, p_n)$ of $P$ such that for every $i,j$ with $1\le i<j\le n$, the points $p_i$ and $p_j$ are on the boundary of the convex hull of the set~$\{p_i, p_{i+1}, \dots, p_j\}$. Clearly, every sweeping sequence of $P$ is also a shelling sequence of~$P$. 

We study the following question: what is the minimum possible number of sweeping or shelling sequences of a set of $n$ points in general position in the plane?

It is easy to see that any set of $n$ points in convex position in the plane has exactly $n!$ shelling sequences and $n\cdot 2^{n-2}$ sweeping sequences. On the other hand, any set of $n$ points in general position has at least $n^2-n$ sweeping sequences obtained by affine projections, or, equivalently, by \emph{parallel sweeps}, where the sweeping line is only being translated.

\subsection{Our results}
Our main result is the following subexponential upper bound on the minimum number of sweeping and shelling sequences.

\begin{theorem}
\label{theorem_hlavni}
There is a set of $n$ points in general position in the plane with at most $2^{O(\log^2 n)}$ shelling sequences, and therefore at most $2^{O(\log^2 n)}$ sweeping sequences. 
\end{theorem}

While the numbers of sweeping and shelling sequences of a given point set may differ wildly, as witnessed by point sets in convex position, we observe that these numbers are actually equal for point sets with a triangular convex hull.

\begin{proposition}
\label{prop_triangular}
If $P$ is a finite set of points in general position in the plane such that the convex hull of $P$ is a triangle, then every shelling sequence of $P$ is also a sweeping sequence of $P$.
\end{proposition}

We prove Proposition~\ref{prop_triangular} in Section~\ref{section_triangular}. In Section~\ref{section_konstrukce}, we introduce the main construction that is used to prove Theorem~\ref{theorem_hlavni} in Section~\ref{section5}. 

In Section~\ref{section_equivalent}, we give several equivalent characterizations of sweeping and shelling sequences. In particular, we show that both types of sequences can be characterized by their subsequences induced by $4$-point subsets.

In Section~\ref{section_notmonotone}, we show that the numbers of sweeping and shelling sequences are not monotone with respect to inclusion: adding one point to a point set may decrease the number of sweeping and shelling sequences.

We leave it open whether there exist arbitrarily large finite sets in general position in the plane with at most polynomially many sweeping sequences.

\subsection{Background and related results}
Our study of sweeping and shelling sequences has been motivated by recent results on peeling sequences defined by Dumitrescu~\cite{Dum22_peeling}. A \emph{peeling sequence} of a point set $P$ is a permutation $(p_1, p_2, \dots, p_n)$ of $P$ such that for every $i \in [n]$, the point $p_i$ is on the boundary of the convex hull of the set $\{p_i, p_{i+1}, \dots, p_n\}$. Let $g(n)$ be the minimum possible number of peeling sequences of a set of $n$ points in general position in the plane. Clearly $g(n)\ge\Omega(3^n)$~\cite{Dum22_peeling},
since the convex hull of any set of at least three points in general position in the plane has at least three vertices. Dumitrescu~\cite{Dum22_peeling} proved the first nontrivial upper bound $g(n)\le2^{O(n\log\log n)}$. Dumitrescu and T\'oth~\cite{DT25_peeling} later constructed a point set that further improved the upper bound to singly exponential, namely, $g(n)\le 12.29^n/100$. They also gave a first upper bound on the minimum number of peeling sequences of a set of $n$ points in $\mathbb{R}^d$ for $d\ge 3$, which has been significantly improved by Simon~\cite{Sim25_minimum}.

We could equivalently define a shelling sequence as follows: a permutation $S$ of a point set $P$ is a shelling sequence if and only if both $S$ and its reverse are peeling sequences. Our construction from Theorem~\ref{theorem_hlavni} shows that the number of shelling sequences may be asymptotically much smaller than the number of peeling sequences of the same point set.

Given a set $P$ of $n$ points in general position in the plane, by connecting each pair of points in $P$ by a straight-line segment we get a \emph{geometric drawing} of the complete graph~$K_n$. \emph{Simple drawings} of graphs require that every pair of edges have at most one point in common, either an endpoint or a proper crossing, which is clearly satisfied if the edges are straight-line segments. Therefore, simple drawings of $K_n$, also called \emph{simple complete topological graphs}, may be considered as a generalization of geometric drawings of $K_n$ and of sets of $n$ points in general position in the plane. Pedro Ramos~\cite{Ram13_egc} introduced the term \emph{shellable drawing} of the complete graph $K_n$: a simple drawing of $K_n$ is called \emph{shellable} if the vertices can be ordered in a sequence $v_1,v_2, \dots,v_n$ such that for every $i,j$ with $1\le i<j\le n$, the vertices $v_i$ and $v_j$ are on the boundary of the outer face of the subdrawing of a complete graph induced by the vertices $v_i, v_{i+1}, \dots, v_j$. This definition generalizes $x$-monotone drawings, and they both satisfy Hill's conjecture on crossing numbers~\cite{AAFRS13_monotone,AAFRS14_shellable,BFK15_crossing}. The class of shellable drawings was then further generalized to several larger classes that still satisfy Hill's onjecture~\cite{AAFRS14_shellable,AAFMMMRRV18_bishellable,MO18_seq-shellable}.
One can naturally define a \emph{shelling sequence} of a drawing of $K_n$ as a linear ordering of its vertices that witnesses its shellability~\cite{BFK15_crossing}.
Clearly, our notion of a shelling sequence of a finite point set is a special case of a shelling sequence of a simple drawing of $K_n$.

By projecting a set $P$ of $n$ points in general position in the plane orthogonally to a rotating oriented line, we get a periodic doubly infinite sequence of $n$-permutations, with period of length $2\cdot {n \choose 2}$, where adjacent permutations differ by a transposition of adjacent elements, and pairs of permutations at distance ${n \choose 2}$ are reverses of each other. The permutations in each period are pairwise different, and each of them corresponds to a ``linear'' sweeping sequence of $P$ obtained by sweeping a line by translation only. Goodman and Pollack~\cite{GP80_classification} generalized this to the notion of an \emph{allowable sequence of permutations}, which is a doubly infinite sequence of $n$-permutations satisfying a certain combinatorial condition on triples of entries. Goodman and Pollack~\cite{GP84_semispaces} later showed that by duality, allowable sequences encode simple arrangements of $n$ pseudolines, and also so-called \emph{pseudoarrangements of $n$ points}, consisting of  $n$ points in the plane and a pseudoline through each pair of the points. Assume that a pseudoarrangement $\mathcal{P}$ represents an allowable sequence $\Sigma$. Then using Levi's enlargement lemma, each permutation in $\Sigma$ can be represented as a circular order of $n$ new pseudolines added to $\mathcal{P}$, each going through a common new point ``at infinity'' and one of the $n$ points of $\mathcal{P}$. 
In this sense, sweeping sequences of a point set~$P$ can be represented as a pseudoline variant of ``views'' of $P$~\cite{KS25_views} from points at infinity.

Direct generalizations of sweeping sequences in higher dimensions have recently been studied under the notion of \emph{pseudosweeps}~\cite{PP24_sweeps} or \emph{broken line shellings}~\cite{HS20_dual}.

By duality, sweeping sequences of a point set $P$ correspond to extensions of the dual line arrangement $L(P)$ by a single pseudoline passing through a fixed cell. The sequence of cells intersected by the new pseudoline has also been called a \emph {minimal gallery}~\cite[Lemma~6.1]{PP24_sweeps}.

When an arrangement of pseudolines is drawn as a wiring diagram, then pseudolines going from the top cell to the bottom cell are also called \emph{cutpaths}~\cite{Knu92_axioms}. Therefore, sweeping sequences of a point set correspond to cutpaths of its dual line arrangement. Traditionally, only the maximum possible number of cutpaths of an arrangement of $n$ pseudolines has been estimated in the literature, since it implies upper bounds on the number of non-isomorphic pseudoline arrangements~\cite{Knu92_axioms,FV11_coding,Dal13_egc}.
The dual line arrangement of a point set from Theorem~\ref{theorem_hlavni} is therefore an example of an arrangement of $n$ lines with at most $2^{O(\log^2 n)}$ cutpaths.

\section{Preliminaries}

\subsection{Equivalent definitions of sweeping and shelling sequences}
\label{section_equivalent}

\begin{figure}
\begin{center}
\includegraphics{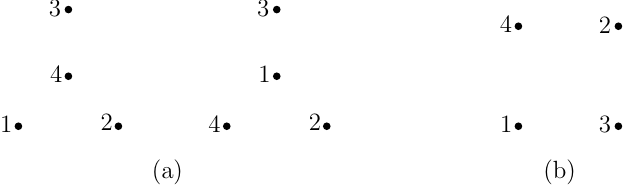}
\end{center}
\caption{(a) Forbidden $4$-element subsequences of shelling sequences. (b) An additional forbidden subsequence of sweeping sequences. The pictures represent order types of the $4$-tuples and also their mirror images. The forbidden subsequence is always $1234$.}
\label{obr_forbidden}
\end{figure}

In this subsection we state and prove several equivalent definitions of sweeping and shelling sequences. In particular, we show that they can be characterized by order types of their $4$-element subsequences. See Figure~\ref{obr_forbidden} for an illustration of the forbidden subsequences. 

\begin{proposition}[Equivalent definitions of sweeping sequences]\label{prop_sweeping}
	Let $P$ be a set of $n$ points in general position in the plane. Let $\rho = (p_1, p_2, \dots, p_n)$ be a permutation of $P$. Then the following conditions are equivalent:
	
	\begin{enumerate}
		\item[{\rm (1)}] $\rho$ is a sweeping sequence of $P$. 
		\item[{\rm (2)}] For every $i \in \{1, 2, \dots, n-1\}$, we have $$\conv{\{p_1, p_2, \dots, p_i\}} \cap \conv{\{p_{i+1}, p_{i+2}, \dots, p_n\}} = \emptyset.$$
        \item[{\rm (3)}] Every $4$-element subsequence $(p_i,p_j,p_k,p_l)$ of $\rho$ is a sweeping sequence of $\{p_i,p_j,p_k,p_l\}$.
		\item[{\rm (4)}] If $\{Q_1, Q_2\}$ is a Radon partition of a  $4$-tuple $Q\subseteq P$, then $Q_1$ does not appear before $Q_2$ in $\rho$.

        In other words, if $Q=\{p_i,p_j,p_k,p_l\}$ with $i<j<k<l$, then 
        \begin{itemize} \label{sweep_forbidden_sequences}
			\item $p_i \notin \conv{\{p_j, p_k, p_l\}}$,
			\item $p_l \notin \conv{\{p_i, p_j, p_k\}}$, and
			\item the segment $p_ip_j$ does not intersect the segment $p_kp_l$.
		\end{itemize} 
	\end{enumerate}
\end{proposition}

\begin{proof}
$(1) \Rightarrow (2)$ Let $\rho = (p_1, p_2, \dots, p_n)$ be a sweeping sequence of $P$ and let $i\in [n-1]$. Let $l_i$ be a position of the sweeping line after it passes over $p_i$. Then the points $\{p_1, p_2, \dots, p_i\}$ are in the same halfplane determined by $l_i$, and the remaining points $\{p_{i+1}, p_{i+2}, \dots, p_n\}$ are in the opposite halfplane. This implies that the convex hulls of $\{p_1, p_2, \dots, p_i\}$ and $\{p_{i+1}, p_{i+2}, \dots, p_n\}$ are disjoint.

$(2) \Rightarrow (1)$ By the hyperplane separation theorem, condition 2) implies that for every $i\in [n-1]$ there exists a line $l_i$ that strictly separates the convex hulls of $A_i=\{p_1, p_2, \dots, p_i\}$ and $B_i=\{p_{i+1}, p_{i+2}, \dots, p_n\}$. In addition, let $l_0=l_n$ be a line disjoint from the convex hull of $P$. For convenience, we also define $A_0=B_n=\emptyset$ and $A_n=B_0=P$. Now for every $i \in [n]$ the lines $l_{i-1}$ and $l_i$ divide the plane into four regions if they cross, or three regions if they are parallel.
See Figure~\ref{obr_partial_sweep}.
One of the regions, say, $R$, contains only the point $p_i$. A~region adjacent to $R$ contains $A_{i-1}$, and the other region adjacent to $R$ contains $B_{i}$. The region opposite to $R$, if it exists, contains no point from $P$. Now it is straightforward to define a partial sweep starting from $l_{i-1}$ and ending at $l_i$, as a rotation of $l_{i-1}$ around its intersection point with $l_i$ or as a translation of $l_{i-1}$ towards $l_i$ if they are parallel. During such a movement, only the point $p_i$ is crossed by the sweeping line. By composing all these partial sweeps, we get a ``half-twist'' sweep starting from $l_0$ and ending at $l_0$, during which the line rotates by 180 degrees, and the points of $P$ are crossed in the order $p_1, p_2, \dots, p_n$. 

\begin{figure}
\begin{center}
\includegraphics{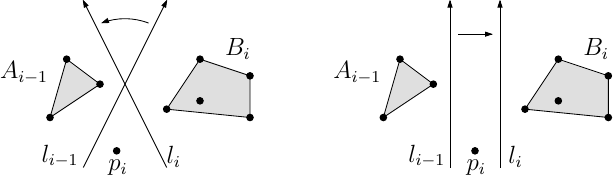}
\end{center}
\caption{Illustration of the proof of the implication $(2) \Rightarrow (1)$ in Proposition~\ref{prop_sweeping}. A partial sweep by a line from $l_{i-1}$ to $l_i$ will pass only over $p_i$.}
\label{obr_partial_sweep}
\end{figure}

$(1) \Rightarrow (3)$ A sweep that produces a sweeping sequence of $P$ also produces a sweeping sequence of every subset of $P$.

$(3) \Rightarrow (4)$ By the implication $(1) \Rightarrow (2)$ applied to the subset $Q=\{p_i,p_j,p_k,p_l\}$, the point $p_i$ is disjoint from the convex hull of $\{p_j,p_k,p_l\}$, the point $p_l$ is disjoint from the convex hull of $\{p_i,p_j,p_k\}$, and the segment $p_ip_j$ is disjoint from the segment $p_kp_l$.

$(4) \Rightarrow (2)$ This implication is a direct consequence of Kirchberger's theorem applied to the sets $\{p_1, \dots, p_i\}$ and $\{p_{i+1}, \dots, p_n\}$. 
\end{proof}

\begin{proposition}[Equivalent definitions of shelling sequences]\label{prop_shelling}
	Let $P$ be a set of $n$ points in general position in the plane. Let $\rho = (p_1, p_2, \dots, p_n)$ be a permutation of $P$. Then the following conditions are equivalent:
	
	\begin{enumerate}
		\item[{\rm (1)}] $\rho$ is a shelling sequence of $P$. 
        \item[{\rm (2)}] Every $4$-element subsequence $(p_i,p_j,p_k,p_l)$ of $\rho$ is a shelling sequence of $\{p_i,p_j,p_k,p_l\}$.
		\item[{\rm (3)}] If $\{Q_1, Q_2\}$ is a Radon partition of a $4$-tuple $Q\subseteq P$ in nonconvex position, then $Q_1$ does not appear before $Q_2$ in $\rho$.

        In other words, if $Q=\{p_i,p_j,p_k,p_l\}$ with $i<j<k<l$, then 
        \begin{itemize} \label{shell_forbidden_sequences}
			\item $p_i \notin \conv{\{p_j, p_k, p_l\}}$, and
			\item $p_l \notin \conv{\{p_i, p_j, p_k\}}$.
		\end{itemize} 
	\end{enumerate}
\end{proposition}

\begin{proof}
$(1) \Rightarrow (2)$ A subsequence of a shelling sequence is again a shelling sequence of the corresponding subset of points.

$(2) \Rightarrow (3)$ If $Q$ is a set of four points in nonconvex position with a point $q\in Q$ in the interior of the convex hull of $Q$, the only permutations of $Q$ that are not shelling sequences of $Q$ are those starting or ending with $q$.

$(3) \Rightarrow (1)$ Let $i,j \in [n]$ with $i<j$. If $p_i$ is not on the boundary of the convex hull of the set $A_{i,j}=\{p_i, p_{i+1}, \dots, p_j\}$, then it is in the interior of the convex hull of~$A_{i,j}$. By Carath\'eodory's theorem, there are three points $p_k,p_l,p_m \in A_{i,j}\setminus \{p_i\}$ such that $p_i \in \mathrm{conv}(\{p_k,p_l,p_m\})$. The argument with $p_j$ is symmetric.
\end{proof}

\begin{corollary}
\label{cor_noncrossing}
Let $P$ be a set of $n$ points in general position in the plane. Let $\rho = (p_1, p_2, \dots, p_n)$ be a permutation of $P$.
Then $\rho$ is a sweeping sequence if and only if $\rho$ is a shelling sequence and the polygonal path $p_1p_2\dots p_n$ is noncrossing.
\end{corollary}

\begin{proof}
The forward implication follows by comparing condition~(3) of Proposition~\ref{prop_shelling} and condition~(4) of Proposition~\ref{prop_sweeping}. For the backward implication, assume that $\rho$ is a shelling sequence such that the polygonal path $p_1p_2\dots p_n$ is noncrossing. We claim that whenever $1\le i<j<k<l\le n$, then the segment $p_ip_j$ does not intersect the segment $p_kp_l$. Suppose for contradiction that $p_ip_j$ intersects $p_kp_l$ for some $i,j,k,l$ with $1\le i<j<k<l\le n$. We may assume that among all such $4$-tuples $\{i,j,k,l\}$, the sum $(j-i)+(l-k)$ is minimum possible. By the assumption that the path $p_1p_2\dots p_n$ is noncrossing, we have $j-i\ge 2$ or $l-k\ge 2$. Without loss of generality, assume that $j-i\ge 2$. Then the polygonal path $p_ip_{i+1}\dots p_j$ does not cross the segment $p_kp_l$, and so the polygonal closed curve $p_ip_{i+1}\dots p_jp_i$ crosses the segment $p_kp_l$ exactly once. Moreover, $p_i$ and $p_l$ are on the boundary of the convex hull of $\{p_i,p_{i+1},\dots,p_l\}$. This implies that $p_l$ is outside of the convex hull of $\{p_i,p_{i+1},\dots,p_j\}$ while $p_k$ is in its interior. Therefore, $p_k$ cannnot be on the boundary of the (larger) convex hull of $\{p_i,p_{i+1},\dots,p_k\}$; this is a contradiction with the condition that $\rho$ is a shelling sequence.
\end{proof}

Proposition~\ref{prop_shelling} and Corollary~\ref{cor_noncrossing} are special cases of more general results on $x$-monotone and shelling sequences of simple drawings of complete graphs~\cite[Theorem 4.6, Lemma~4.8]{BFK15_crossing}.
\subsection{Non-monotonicity}\label{section_notmonotone}

Here we show that the numbers of sweeping and shelling sequences of point sets are in general not monotone with respect to the inclusion order.

\begin{proposition}
\label{prop_nonmonotone}
There is a finite set $P$ in the plane and a point $p_0\in P$ such that the numbers of sweeping and shelling sequences of $P\setminus\{p_0\}$ are larger than those of $P$. 
In particular, there are sets $P_n$ of $n+1$ points with $2^n+2(n-1)$ sweeping (and shelling) sequences that have a subset $Q_n$ of $n$ points with $n\cdot 2^{n-2}$ sweeping sequences. For $n\ge 6$, the subset $Q_n$ has more sweeping sequences than $P_n$.
\end{proposition}

\begin{figure}
\begin{center}
\includegraphics{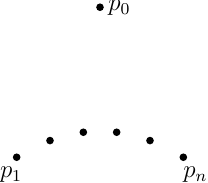}
\end{center}
\caption{Illustration of the proof of Proposition~\ref{prop_nonmonotone}. By removing the point $p_0$ from the boundary of the convex hull, the number of sweeping sequences of the remaining subset increases.}
\label{obr_nonmonotone}
\end{figure}

\begin{proof}
Let $P_n=\{p_0,p_1,\dots,p_n\}$ be a set of $n+1$ points whose convex hull is the triangle~$p_0p_1p_n$, and the vertices $p_1,p_2,\dots,p_n$ form a ``flat'' convex $n$-gon. Let $Q_n=P_n\setminus \{p_0\}$. The number of sweeping sequences of $Q_n$ is $n\cdot 2^{n-2}$, since there are $n$ choices for the first point, and then in each but the last step we can choose one of the two extreme points along the perimeter of the convex hull.

Now we determine the set of shelling sequences of $P_n$. Every shelling sequence of $P_n$ must start and end with one of the three points $p_0,p_1,p_n$. 

Let $\rho$ be a shelling sequence starting with $p_1$ and ending with $p_n$. We claim that $\rho$ must contain the subsequence $p_1p_2\dots p_n$. Suppose for contradiction that for some $i,j$ with $1<i<j<n$, the sequence $\rho$ contains the subsequence $p_1p_jp_ip_n$. If $p_0$ appears before $p_i$ in $\rho$, then the $4$-tuple $p_0,p_1,p_i,p_j$ violates condition 3) of Proposition~\ref{prop_shelling}, since $p_i\in \mathrm{conv}\{p_0,p_1,p_j\}$ and $p_i$ appears as the last point from the $4$-tuple in $\rho$. Similarly, if $p_0$ appears after $p_j$ in $\rho$, then the $4$-tuple $p_0,p_i,p_j,p_n$ violates condition 3) of Proposition~\ref{prop_shelling}, since $p_j\in \mathrm{conv}\{p_0,p_i,p_n\}$ and $p_j$ appears as the first point from the $4$-tuple in $\rho$. On the other hand, every sequence obtained from $p_1p_2\dots p_n$ by inserting $p_0$ is a shelling (and also sweeping) sequence of $P_n$. Therefore, there are exactly $n-1$ shelling sequences starting with $p_1$ and ending with $p_n$, and symmetrically $n-1$ shelling sequences starting with $p_n$ and ending with $p_1$.

Now let $\rho$ be a shelling sequence starting with $p_0$. Let $p_i$ be the second point in $\rho$. For every $j,k$ with $i<j<k\le n$, the point $p_j$ must appear before $p_k$ by condition 3) of Proposition~\ref{prop_shelling}. This implies that $\rho$ contains the subsequence $p_ip_{i+1}\dots p_n$. Symmetrically, for every $j,k$ with $k<j<i$, the point $p_j$ must appear before $p_k$, and consequently $\rho$ contains the subsequence $p_ip_{i-1}\dots p_1$. On the other hand, any ``amalgamation'' sequence satisfying these conditions is a shelling (and also sweeping) sequence of $P_n$. Given such a sequence $\rho$, we can define a mapping $f$ from $\{3,4,\dots,n+1\}$ to $\{0,1\}$ by assigning $1$ to the position $j$ if the index of the point $\rho(j)$ is larger than the index of the point $\rho(2)$ on second position. The mapping $f$ is a one-to-one correspondence between shelling sequences starting with $p_0$ and characteristic functions of subsets of an $(n-1)$-element set. Therefore, the number of shelling sequences of $P_n$ starting with $p_0$ is exactly $2^{n-1}$. Symmetrically, there are $2^{n-1}$ shelling sequences of $P_n$ ending with $p_0$.

The total number of shelling sequences of $P_n$ is therefore $2\cdot 2^{n-1} + 2(n-1) = 2^{n} + 2(n-1)$. Moreover, each of these shelling sequences is also a sweeping sequence of $P_n$.
\end{proof}

\section{Triangular convex hull}
\label{section_triangular}
In this section we prove Proposition~\ref{prop_triangular}.

\begin{figure}
\begin{center}
\includegraphics{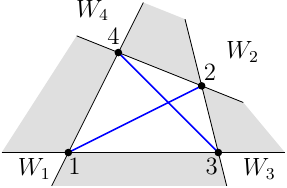}
\end{center}
\caption{Illustration of the proof of Proposition~\ref{prop_triangular} and Lemma~\ref{lemma_empty_wedges}. If $1234$ is a subsequence of a shelling sequence of a point set $P$ with a triangular convex hull, such that the segments $12$ and $34$ cross and the convex hull of $\{1,2,3,4\}$ is inclusion-maximal, then the four open wedges $W_1, W_2, W_3$ and $W_4$ are disjoint with $P$. Hence, outside of the convex hull of $\{1,2,3,4\}$, points of $P$ can appear only in the four shaded regions, but this leads to a contradiction.}
\label{obr_1234}
\end{figure}

Let $P$ be a finite set of points in general position in the plane such that the convex hull of $P$ is a triangle. Let $\rho$ be a shelling sequence of $P$. Suppose for contradiction that $\rho$ is not a sweeping sequence of $P$. Then by Corollary~\ref{cor_noncrossing}, the polygonal path determined by $\rho$ contains a pair of crossing segments. Let $X$ be the set of all $4$-point subsets $\{q_1,q_2,q_3,q_4\}$ of $P$ such that if $q_1q_2q_3q_4$ is a subsequence of $\rho$ then the segments $q_1q_2$ and $q_3q_4$ cross. By the assumption $X$ is nonempty. We take a $4$-tuple from $X$ whose convex hull is maximal in inclusion and we label the four points $1,2,3,4$ in the order as they appear in $\rho$, so that $12$ crosses $34$. Then the vertices of the convex hull of $\{1,2,3,4\}$ are $1,4,2,3$ in clockwise or counterclockwise order; see Figure~\ref{obr_1234}. 

The four lines $14,42,23,31$ determine four open halfplanes $H_{14},H_{42},H_{23},H_{31}$ disjoint with the set $\{1,2,3,4\}$. These halfplanes determine four wedges $W_1=H_{14}\cap H_{31}$, $W_2=H_{42}\cap H_{23}$, $W_3=H_{23}\cap H_{31}$ and $W_4=H_{14}\cap H_{42}$ whose corners are $1,2,3$ and $4$, respectively.

\begin{lemma}
\label{lemma_empty_wedges}
We have $P\cap (W_1\cup W_2 \cup W_3 \cup W_4) = \emptyset$.
\end{lemma}

\begin{proof}
Let $a\in P$ be a point such that $a1234$ is a subsequence of $\rho$. If $a\in W_1$, then the segments $a2$ and $34$ cross, so the $4$-tuple $\{a,2,3,4\}$ belongs to $X$, but $\mathrm{conv}(\{a,2,3,4\}) \supset \mathrm{conv}(\{1,2,3,4\})$; a contradiction with the maximality of $\mathrm{conv}(\{1,2,3,4\})$.

If $a\in W_2$, then the segments $a1$ and $34$ cross, so the $4$-tuple $\{a,1,3,4\}$ belongs to $X$, but $\mathrm{conv}(\{a,1,3,4\}) \supset \mathrm{conv}(\{1,2,3,4\})$.

If $a\in W_3$, then $3\in \mathrm{conv}(\{1,2,a\})$, which contradicts condition 3) of Proposition~\ref{prop_shelling}. Similarly if $a\in W_4$, then $4\in \mathrm{conv}(\{1,2,a\})$, again a contradiction with condition 3) of Proposition~\ref{prop_shelling}.

If $e\in P$ is a point such that $1234e$ is a subsequence of $\rho$, by a symmetrical argument we can show that $e \notin W_1\cup W_2 \cup W_3 \cup W_4$.

Let $b\in P$ be a point such that $1b234$ is a subsequence of $\rho$. If $b\in W_1$, then the segments $b2$ and $34$ cross, so the $4$-tuple $\{b,2,3,4\}$ belongs to $X$, but $\mathrm{conv}(\{b,2,3,4\}) \supset \mathrm{conv}(\{1,2,3,4\})$.

If $b\in W_2$, then the segments $1b$ and $34$ cross, so the $4$-tuple $\{1,b,3,4\}$ belongs to $X$, but $\mathrm{conv}(\{1,b,3,4\}) \supset \mathrm{conv}(\{1,2,3,4\})$.

If $b\in W_3$, then $3\in \mathrm{conv}(\{1,2,b\})$. If $b\in W_4$, then $4\in \mathrm{conv}(\{1,2,b\})$. In both cases we get a contradiction with condition 3) of Proposition~\ref{prop_shelling}.

If $d\in P$ is a point such that $123d4$ is a subsequence of $\rho$, by a symmetrical argument we can again show that $d \notin W_1\cup W_2 \cup W_3 \cup W_4$.

Let $c\in P$ be a point such that $12c34$ is a subsequence of $\rho$. If $c\in W_1$, then the segments $2c$ and $34$ cross, so the $4$-tuple $\{2,c,3,4\}$ belongs to $X$, but $\mathrm{conv}(\{2,c,3,4\}) \supset \mathrm{conv}(\{1,2,3,4\})$.

If $c\in W_2$, then the segments $1c$ and $34$ cross, so the $4$-tuple $\{1,c,3,4\}$ belongs to $X$, but $\mathrm{conv}(\{1,c,3,4\}) \supset \mathrm{conv}(\{1,2,3,4\})$.

The cases when $c\in W_3$ or $c\in W_4$ are symmetric.
\end{proof}

Now we finish the proof of Proposition~\ref{prop_triangular}. Let $x,y,z$ be the three vertices of the convex hull of $P$. By Lemma~\ref{lemma_empty_wedges}, the points $x,y,z$ cannot lie inside the wedges $W_1,W_2,W_3,W_4$, so they can only lie in the complementary regions inside the halfplanes $H_{14},H_{42},H_{23},H_{31}$, or they can coincide with one of the points $1,2,3,4$. Let $k=\lvert\{x,y,z\}\cap\{1,2,3,4\}\rvert$. We will now consider each possible value of $k$ and derive a contradiction. If $k=3$ then one of the points $1,2,3,4$ is outside of the convex hull of $\{x,y,z\}$. If $k=2$ then the five points in $\{x,y,z\}\cup\{1,2,3,4\}$ are in convex position, so at least two of the points $1,2,3,4$ lie outside of the convex hull of $\{x,y,z\}$. If $k=1$ then the two points in $\{x,y,z\}\setminus\{1,2,3,4\}$ may lie in two opposite regions, in which case $\{x,y,z\}\cup\{1,2,3,4\}$ are in convex position, or they lie in adjacent regions or in the same region, in which case the convex hull of $\{x,y,z\}\cup\{1,2,3,4\}$ has five or six vertices. If $k=0$ then at least one of the halfplanes $H_{14},H_{42},H_{23},H_{31}$ is disjoint with $\{x,y,z\}$, but then at least the two of the points $1,2,3,4$ on the boundary of the halfplane are not in the convex hull of $\{x,y,z\}$. In each of the cases we can conclude that $P$ has at least one point outside of the triangle $xyz$, which is a contradiction.

\section{The construction}
\label{section_konstrukce}
In this section, for every $n$, we construct a point set $X_n$ with $n+1$ points, which we call the \emph{double-jet}, that is used to prove Theorem~\ref{theorem_hlavni} in the next section. 

Before the main construction, we first describe an auxiliary point set $X_{s,t}$ that is a superset of the main double-jet construction. 

We start with notation and definitions. Let $S$ be a point set with no two points on the same vertical or horizontal line, and no two pairs of points in $S$ forming parallel lines. Let $x$ and $y$ be two points in $S$, and let $k$ and $l$ be two lines determined by pairs of points in $S$. We denote by $\slope{xy}$ the \emph{slope} of the undirected line $xy$, that is, the tangent of the counter-clockwise angle between the $x$-axis and the line $xy$. We denote by $\mathcal{L}(S)$ the set of all lines determined by pairs of points in $S$.
We define a binary relation $\prec$ on $\mathcal{L}(S)$ as follows: $k\prec l$ if and only if $\slope{k} < \slope{l}$. We also write $0 \prec k$ when $0 < \slope{k}$, and we extend the relation $\prec$ to subsets of $\mathcal{L}(S)$; that is, for any subsets $K, L$ of $\mathcal{L}(S)$, we write $K\prec L$ if for all $k' \in K$ and $l' \in L$ we have $k' \prec l'$. Since no two lines in $\mathcal{L}(S)$ have the same slope, the relation $\prec$ defines a strict linear order on $\mathcal{L}(S)$.

Note that $\prec$ is a linear order on $\mathcal{L}(S)$ with lines ordered from bottom to top at sufficiently large $ x$-coordinate. In our construction, the slopes of all lines in $\mathcal{L}(X_n)$ are positive, thus $\prec$ is also identical to the linear order on $\mathcal{L}(X_n)$ with lines ordered from left to right at sufficiently small $y$-coordinate.

\subsection{Auxiliary superset}
For every pair of natural numbers $s,t$, we construct a set $X_{s,t}$ of $st + 1$ points. For certain values of $s$, $t$, and $n$, the set $X_{s,t}$ will serve as a superset of $X_n$.

The construction is iterative; the set $X_{s,t}$ consists of a point $a_{0,0}$ at the origin and $s$ \emph{layers} $L_1, \dots, L_s$, each containing $t$ points. 

The $k$th layer $L_k$ consists of points labeled $a_{k,1}, \dots, a_{k,t}$. We place these layers and points iteratively: layers with smaller indices come first, and within each layer, points with smaller indices come first. 

For each point $a_{k,i}$, we denote by $P_{k,i}$ the set of all points placed before $a_{k,i}$.  Additionally, for each point $a_{k,i}$, we denote by $\mathcal{C}_{k,i}$ the set of all lines $a_{k,i}x$ where $x$ is in $P_{k,i}$. Finally, for each point $a_{k,i}$, we denote the set $\bigcup_{j=1}^{k}\mathcal{C}_{j,i}$ as the \emph{bundle} $\mathcal{B}_{k,i}$. Equivalently, we have $\mathcal{B}_{1,i} = \mathcal{C}_{1,i}$ and $\mathcal{B}_{k,i} = \mathcal{C}_{k,i} \cup \mathcal{B}_{k-1,i}$ for all $i$ and $k>1$.

\begin{figure}
\centering
\includegraphics[]{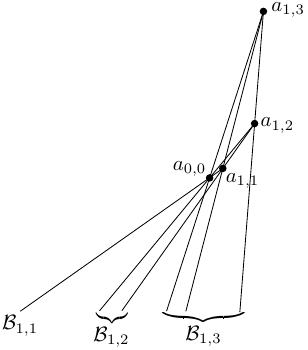}
\caption{Illustration of the first layer (with only 3 points) and the point $a_{0,0}$. Note that for the first layer we have $\mathcal{B}_{1,i} = \mathcal{C}_{1,i}$ for every $i$. Also notice that the lines in $\mathcal{B}_{1,i}$ have smaller slopes than those in $\mathcal{B}_{1,j}$ for $j>i$.}
\label{fig:Layer1}
\end{figure}

We start with the layer $L_1$. We place $a_{1,1}$ to the right and above $a_{0,0}$. For every $i \ge 2$, we place $a_{1, i}$ to the right and sufficiently above $a_{1,i-1}$ so that all the slopes of lines in $\mathcal{B}_{1,i}$ are larger than the slopes of lines in $\mathcal{L}(P_{1,i})$. Note that $a_{0,0}a_{1,1}a_{1,2}\dots a_{1,t}$ forms a convex polygon. For a concrete example, the points $a_{1,i}$ can lie on the graph of the factorial function, with $a_{1, i}=(i, i!)$. See Figure~\ref{fig:Layer1} for a visualization.

By definition, we have \[
0\prec \mathcal{B}_{1,1} \prec \mathcal{B}_{1,2} \prec \dots \prec \mathcal{B}_{1,t}.
\]

Additionally, since $a_{0,0}a_{1,1}a_{1,2}\dots a_{1,t}$ forms a convex polygon, we have the following, more precise, linear order on $\mathcal{L}(\{a_{0,0}\} \cup L_1)$:
\begin{align*}
& \ \ \ \ a_{1,1}a_{0,0} \prec  \\
& \prec a_{1,2}a_{0,0}\prec a_{1,2}a_{1,1} \prec  \\
& \dots \\
& \prec a_{1,t}a_{0,0} \prec a_{1,t}a_{1,1} \prec a_{1,t}a_{1,2} \prec \dots \prec a_{1,t}a_{1,t-1}.
\end{align*}

For choosing the points in the remaining layers, we need the following observation.

\begin{observation}\label{observation_farpoint}
    Let $S$ be a finite set of points in the plane and let $\ell$ be a line with a finite slope $\slope{\ell}\neq 0$. Then for every $\varepsilon>0$, there exists a positive number $d$ such that for every $y\in S$ and for every point $x$ on $\ell$ with either $y$-coordinate larger than $d$ or smaller then $-d$ we have 
    \[
    \slope{\ell} - \varepsilon < \slope{xy} < \slope{\ell} + \varepsilon.
    \]
    \par\nopagebreak\vspace{-\baselineskip}\qed
\end{observation}

We place the points $a_{k,i}$ of the remaining layers inductively in the following way, assuming that $ 0\prec \mathcal{B}_{k-1,1} \prec \mathcal{B}_{k-1,2} \prec \dots \prec \mathcal{B}_{k-1,t}$:
\begin{itemize}
\item For odd $k$, the point $a_{k,i}$ lies above and to the right of $P_{k,i}$; for even $k$, it lies below and to the left of $P_{k,i}$. 
\item For odd $k$, the point $a_{k,i}$ lies above the bundle $\mathcal{B}_{k-1,j}$ for all $j\le i$ and below it for all $j>i$. For even $k$, the point $a_{k,i}$ lies below the bundle $\mathcal{B}_{k-1,j}$ for all $j\le i$ and above it for all $j>i$.
\item If $i<t$, we choose a line $l_{k,i}$ going through the origin such that $\mathcal{B}_{k-1,i} \prec l_{k,i} \prec \mathcal{B}_{k-1,i+1}$. By Observation~\ref{observation_farpoint}, we can choose the point $a_{k,i}$ as a point on the line $l_{k,i}$ sufficiently far so that $\mathcal{B}_{k-1,i} \prec \mathcal{C}_{k,i} \prec \mathcal{B}_{k-1,i+1}$. 

In addition, we choose $l_{k,t}$ as a line going through the origin such that $\mathcal{B}_{k-1,t} \prec l_{k,t}$. By Observation~\ref{observation_farpoint}, we can choose the point $a_{k,t}$ as a point on the line $l_{k,t}$ sufficiently far so that $\mathcal{B}_{k-1,t} \prec \mathcal{C}_{k,t}$.  
\end{itemize}

\begin{figure}
\centering
\includegraphics[]{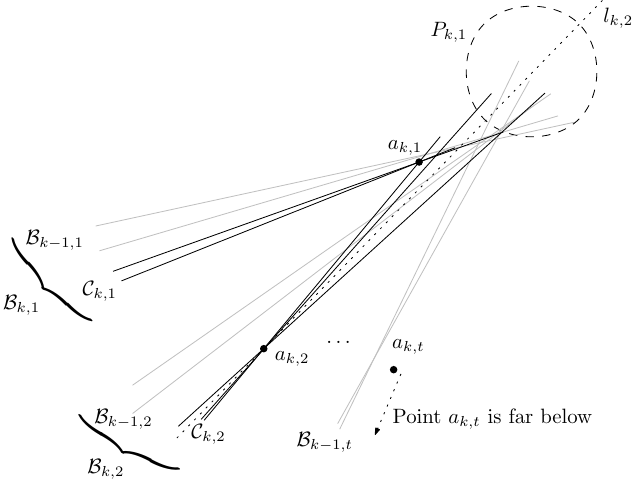}
\caption{An illustration of the construction of an even layer of $X_{s,t}$. Every point $a_{k,i}$ is placed below and to the left of $P_{k,i}$, and between the bundles $\mathcal{B}_{k-1,i}$ and $\mathcal{B}_{k-1,i+1}$. Additionally, as shown for $a_{k,2}$, the point $a_{k,i}$ is placed sufficiently far down on the line $l_{k,i}$, for which we have $\mathcal{B}_{k-1,i} \prec l_{k,i} \prec \mathcal{B}_{k-1,i+1}$. This guarantees that $\mathcal{B}_{k-1,i} \prec \mathcal{C}_{k,i} \prec \mathcal{B}_{k-1,i+1}$. The point $a_{k,t}$ should be much further down, as the arrow shows.}
\label{fig:EvenLayer}
\end{figure}

\begin{figure}
    \centering
    \includegraphics[]{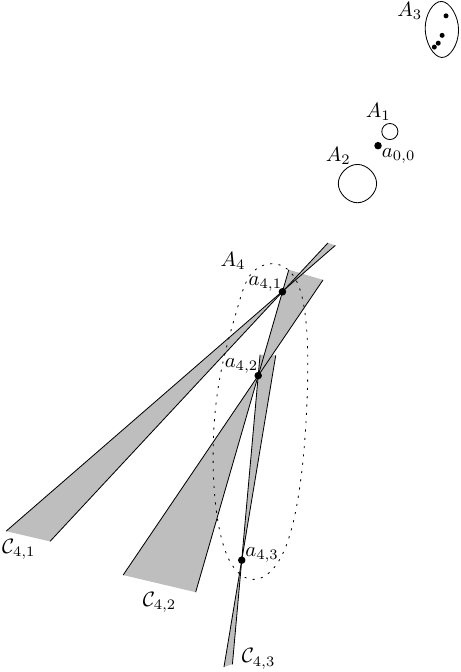}
    \caption{A schematic illustration of the first four layers of $X_{s,t}$. The layers should be much farther apart. The shaded region indicates the approximate location of the sets $\mathcal{C}_{4,i}$.}
    \label{fig:Layers}
\end{figure}

See Figure~\ref{fig:EvenLayer} for an illustration of the construction of an even layer. See Figure~\ref{fig:Layers} for an approximate illustration of the first four layers of $X_{s,t}$. 

The feasibility of the construction follows from the following proposition.
\begin{proposition}\label{prop_line_slopes}
    For every layer $L_k$, we have
    \[ 
    0\prec \mathcal{B}_{k,1} \prec \mathcal{B}_{k,2} \prec \dots \prec \mathcal{B}_{k,t}.
    \]
\end{proposition}

\begin{proof}
    We have already observed that the proposition holds for the first layer. The rest follows by induction: For every point $a_{k,i}$ in layer $L_k$, we have $\mathcal{B}_{k,i} = \mathcal{B}_{k-1,i} \cup \mathcal{C}_{k,i}$. Thus, by construction, if $\mathcal{B}_{k-1,i} \prec \mathcal{B}_{k-1,i+1}$, then $\mathcal{B}_{k,i} \prec \mathcal{B}_{k,i+1}$.
\end{proof}

We now observe that each layer forms a convex polygon and restate the main fact about the mutual positions of lines and points from the construction. 

\begin{proposition} \label{prop_convexlayer}
    Let $L_k$ be a layer of $X_{s,t}$, and let $x$ be a point in $P_{k,1}$. If $k$ is odd, then the points $x, a_{k,1}, a_{k,2}, \dots, a_{k,t}$, in this order, lie on the graph of an increasing convex function. If $k$ is even, then the points $a_{k,t}, a_{k,t-1}, \dots, a_{k,1}, x$, in this order, lie on the graph of an increasing concave function.
\end{proposition}

\begin{proof}
The proposition holds for $k=1$ by the construction of the first layer. We prove it for even $k$; the proof for odd $k>1$ is analogous. By construction, $\mathcal{C}_{k,1} \prec \mathcal{B}_{k-1,2} \prec \mathcal{C}_{k,2}$, so $\slope{xa_{k,1}} < \slope{a_{k-1,1}a_{k-1,2}} < \slope{a_{k,1}a_{k,2}}$. Similarly, for every $1 < i < t$, we have $\slope{a_{k,i-1}a_{k,i}} < \slope{a_{k,i}a_{k,i+1}}$ since $\mathcal{C}_{k,i} \prec \mathcal{B}_{k-1,i+1} \prec \mathcal{C}_{k,i+1}$ by construction. Furthermore, by construction, every point of the chain $xa_{k,1}a_{k,2}\dots a_{k,t}$ lies to the left and below its predecessor. Thus, every consecutive triple of points in the chain $a_{k,t}a_{k,t-1}\dots a_{k,1}$ lies on the graph of an increasing concave function, and the proposition follows.
\end{proof}

\begin{proposition}\label{prop_point-line}
    Let $a_{k_1, i_1}, a_{k_2, i_2}, a_{k_3, i_3}$ be three distinct points of $X_{s,t}$ that were placed in this order, that is $k_1\le k_2 \le k_3$ and if $k_1 = k_2$ then $i_1 < i_2$ and if $k_2 = k_3$ then $i_2 < i_3$. Then the point $a_{k_3, i_3}$ lies below the line $a_{k_1, i_1}a_{k_2, i_2}$ if and only if either $k_3$ is even and $i_2 \le i_3$ or $k_3$ is odd and $i_2 > i_3$.
\end{proposition}

\begin{proof}
 If $k_3=k_2$, Proposition~\ref{prop_convexlayer} implies the result. Otherwise, $k_3>k_2\ge1$. Since $a_{k_3, i_3}$ was placed last, we have $a_{k_2,i_2}a_{k_1,i_1} \in \mathcal{B}_{k_3-1, i_2}$. The proposition then holds by construction.       
\end{proof}

\subsection{Main point set}
We show how to obtain the set $X_n$ with $n+1$ points as a subset of the set $X_{s,t}$ for $s=\lfloor\log_2(n)\rfloor + 1$ and $t = n$. 
We select the point $a_{0,0}$ and a certain number of points from the layer $L_1$; we will specify the precise number later in this subsection. From each remaining layer $L_k$, we select at least half the number of points selected in the previous layer, until, in the last layer $L_s$, we select only one or two points. Additionally, the indices of points selected in layer $L_k$ are a subset of those selected in layer $L_{k-1}$, and for every pair of indices of consecutive points selected from $L_{k-1}$, at least one is also an index of a point selected from $L_k$. Finally, we always select the last point of every layer. For each layer $L_k$, we call the layer consisting only of the selected points from $L_k$ the layer $L'_k$. Intuitively, we can do this selection by taking roughly half of the points from each subsequent layer. We define one such selection explicitly for completeness. 

\begin{figure}
    \centering
    \includegraphics[]{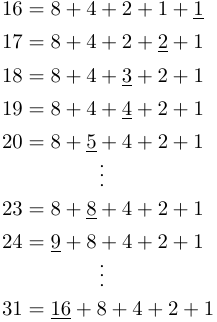}
    \caption{An illustration of determining the sizes of layers $L'_i$ of $X_n$ that are selected as subsets of layers $L_i$ of $X_{\lfloor\log_2(n)\rfloor + 1,n}$. For example if $n = 20$ the layers $L'_1, L'_2, L'_3, L'_4, L'_5$ have sizes $8,5,4,2,1$, respectively. The underlined number $f_k(n)$ is the one that is larger than $f_k(n-1)$.}
    \label{fig:layer_sizes}
\end{figure}

For every $k \in [s]$, let $f_k(n)$ denote the number of points in $L'_k$. Instead of selecting the points in all $L'_k$ directly, we first define all the numbers $f_k(n)$. Furthermore, to better understand our definition of $f_k(n)$, we show how to define it not only for $n$ but for all numbers between $2^{s-1}$ and $2^s-1$.  First, we define $f_s(2^{s-1}) = 1$ and $f_{k}(2^{s-1}) = 2^{s-1-k}$ for all $k \in [s-1]$. Next, we define the numbers $f_{k}(2^{s-1}+2^r + u-1)$ for every $k, r, u$ such that $k\in [1,s]$, $r\in[0,s-2]$ and $u\in[1,2^{r}]$ in the following way (see Figure~\ref{fig:layer_sizes} for an illustrative example): 
\[
f_{k}(2^{s-1}+2^r + u -1) =
\begin{cases}
  1 & \text{if $k=s$}, \\
  2^{s-k} & \text{if $s-1-r<k<s$},\\
  2^{s-k-1}+u & \text{if $k=s-1-r$},\\
  2^{s-k-1} & \text{if $k<s-1-r$}.\\
\end{cases}
\]

We easily observe that the numbers $f_k(n)$ have the desired properties.

\begin{observation}
For every $k \in [s-1]$, we have $f_k(n)\le f_{k-1}(n) \le 2f_k(n)$. Additionally, we have $f_1(n) + f_2(n) + \dots + f_s(n)=n$.
\end{observation}
\begin{proof}
    If $n=2^{s-1}$, the first part is immediate and the second part follows by summing a geometric sequence. Otherwise, there exist numbers $r$ and $u$ such that  $r\in[0,s-2]$, $u\in[1,2^{r}]$ and $n=2^{s-1}+2^r + u -1$. Thus, we can write the numbers $f_1(n), f_2(n),\dots,f_s(n)$ in order as 
    \[
    2^{s-1-1}, 2^{s-1-2}, \dots, 2^{r+1}, 2^{r} + u, 2^{r}, \dots, 2^{s-(s-2)}, 2^{s-(s-1)}, 1.
    \]
    Again, it is straightforward to verify both parts of the observation.
\end{proof}

For every $k$, we define $f_k$ as $f_k=f_k(n)$.

To select the points that are in $X_n$, we define increasing functions 
\[
\varphi_k: \{1, \dots,  f_k\} \rightarrow \{1, \dots, t\}
\]
for each $k \in [s]$, so that 
\[
L'_k=\{a_{k,\varphi_k(i)}; i \in [f_k]\}.
\]
We denote the set of indices selected in layer $L'_k$ by $J_k$; that is, 
\[
J_k = \mathrm{Rng}(\varphi_k)=\{\varphi_k(1), \varphi_k(2), \dots, \varphi_k(f_k)\}.
\]
First, we define $\varphi_1$ as $\varphi_1(i) = t-f_1+i$ for all $i \in [f_1]$, in other words, $L'_1$ contains the last $f_1$ points of layer $L_1$. We define the remaining $\varphi_k$ inductively:
\begin{itemize}
    \item Let $e = f_{k} - f_{k+1}$, that is, there are $e$ fewer points in the layer $L'_{k+1}$ then in the layer $L'_{k}$.
    \item From the last $2e$ indices of layer $L'_{k}$ every other index is also in layer $L'_{k+1}$ and all remaining indices of $L'_{k}$ are also in $L'_{k+1}$. Namely, we set \[J_{k+1} = J_{k} \setminus \{\varphi_{k}(f_{k}-1), \varphi_{k}(f_{k}-3), \varphi_{k}(f_{k}-5), \dots, \varphi_{k}(f_{k}-(2e-1))\}.\]
    Finally, we label the indices in $J_{k+1}$ by $\varphi_{k+1}(1), \varphi_{k+1}(2), \dots, \varphi_{k+1}(f_{k+1})$ ordered from the smallest.   
\end{itemize}

We reiterate the main properties of selected points. 

\begin{observation}\label{obs_everyotherpoint}
    For every layer $L'_k$ with $k\in [s-1]$, and for every $i\in [f_k - 1]$, at least one of the indices $\varphi_{k}(i),\varphi_{k}(i+1)$ is also in $J_{k+1}$. In other words, at least one of the points $a_{k+1, \varphi_{k}(i)}, a_{k+1, \varphi_{k}(i+1)}$ is in $L'_{k+1}$. Additionally, the last point $a_{j,t}$ of every layer $L_j$  is also the last point $a_{j, \varphi_{j}(f_j)}$ of the layer $L'_j$. 
\end{observation}

\section{Construction analysis}\label{section5}

Let $S$ be a subset of $X_n$. We say that a permutation $\alpha$ of $S$ is \emph{$X_n$-sweepable} if there exists a sweeping sequence $\rho$ of $X_n$ such that $\alpha$ is a subsequence of $\rho$.
We start by analyzing $X_n$-sweepable permutations of single layers. Afterwards, we analyze how $X_n$-sweepable permutations of layers combine to form full sweeping sequences of $X_n$.

We introduce a local configuration that often occurs in the point set $X_n$ and is an obstruction to sweeping sequences of $X_n$.

\begin{definition}
        Let $x_1, x_2, x_3, x_4$ be points that form a convex polygon $x_1x_2x_3x_4$ such that the rays $x_1x_2$ and $x_4x_3$ cross. Let $y$ be a point in the interior of the wedge formed by the rays $x_1x_2$ and $x_4x_3$. We say that $y$ \emph{blocks} the polygon $x_1x_2x_3x_4$.
\end{definition} 

We now prove that this configuration is indeed an obstruction to sweeping sequences of $X_n$.  

\begin{figure}
    \centering
    \includegraphics[]{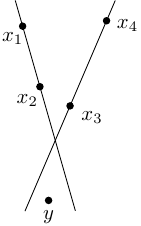}
    \caption{An illustration of a blocking configuration from Lemma~\ref{lemma_blocking_conf}. The permutations $x_2x_1x_4x_3$ and $x_3x_4x_1x_2$ cannot be $X_n$-sweepable because $y$ blocks the polygon $x_1x_2x_3x_4$.}
    \label{fig:blocking_config}
\end{figure}

\begin{lemma}\label{lemma_blocking_conf}
    Let $x_1, x_2, x_3, x_4, y$ be distinct points in $X_n$ such that $y$ blocks the polygon $x_1x_2x_3x_4$. Then neither $x_2x_1x_4x_3$ nor $x_3x_4x_1x_2$ is $X_n$-sweepable.  
\end{lemma}
The situation is illustrated in Figure~\ref{fig:blocking_config}.

\begin{proof}
    We prove that $x_2x_1x_4x_3$ is not a subsequence of any sweeping sequence of the set $\{x_1, x_2, x_3, x_4, y\}$. Thus, $x_2x_1x_4x_3$ is not a subsequence of any sweeping sequence of $X_n$. Symmetrically, $x_3x_4x_1x_2$ is not a subsequence of any sweeping sequence of $\{x_1, x_2, x_3, x_4, y\}$ or of $X_n$.

    For contradiction, suppose that $x_2x_1x_4x_3$ is a subsequence of a sweeping sequence $\rho$ of $\{x_1, x_2, x_3, x_4, y\}$.

    We see that $x_3 \in \conv{\{y, x_1, x_4\}}$ and $x_2 \in \conv{\{y, x_1, x_4\}}$. Therefore, by condition~4) of Proposition \ref{prop_sweeping}, $y$ cannot appear before $x_3$ or after $x_2$ in $\rho$. Thus, $\rho$ cannot exist, a contradiction.    
\end{proof}

Lemma~\ref{lemma_blocking_conf} together with condition 4) of Proposition \ref{prop_sweeping} are the primary tools we use to analyze sweeping sequences of $X_n$.

\subsection{Sweeping sequences of single layer}
Let $r$ be an index of a layer in $X_n$ with at least three points. Let $m = f_r$. We use the following, more convenient notation for its points: $a_i = a_{r,\varphi_r(i)}$ for $i\in [m]$. In particular, since $m\ge3$, these points cannot be from the last layer. Let $a_0$ be an arbitrary point in $\{a_{0,0}\} \cup L'_{1} \cup L'_{2} \cup \dots \cup L'_{r-1}$.

In this subsection, we analyze how $X_n$-sweepable permutations of $L'_r \cup \{a_0\}$ and $L'_r$ look like. In particular, we prove the following lemmas. The lemmas differ only in the inclusion of the point $a_0$, but it will be advantageous in the next section to have them stated separately.

\begin{lemma}\label{lemma_singlelayerplus}
    Let $\rho$ be an $X_n$-sweepable permutation of $L'_r \cup \{a_0\}$. Let $h$ be the position of~$a_0$ in $\rho$; that is, $h$ is the integer such that $a_0=\rho(h)$. Then the permutation $\rho$ satisfies at least one of the following conditions:
    \begin{enumerate}
        \item[{\rm 1)}] $h<m+1$ and $\rho$ is a permutation $a_ma_{m-1}\dots a_{m-h+2}a_0K$ where $K$ contains the subsequence $a_1a_2\dots a_{m-h-1}$. The remaining two points, $a_{m-h}$ and $a_{m-h+1}$ (if $h=m$, just the point $a_1$), can be in any place in $K$.
        
        \item[{\rm 2)}] $h>1$ and $\rho$ is a permutation $La_0a_{h}a_{h+1}\dots a_{m}$ where $L$ contains the subsequence $a_{h-3}a_{h-4}\dots a_{1}$. The remaining two points, $a_{h-2}$ and $a_{h-1}$ (if $h=2$, just the point $a_1$), can be in any place in $L$.
    \end{enumerate}
\end{lemma}

\begin{figure}
    \centering
    \includegraphics[]{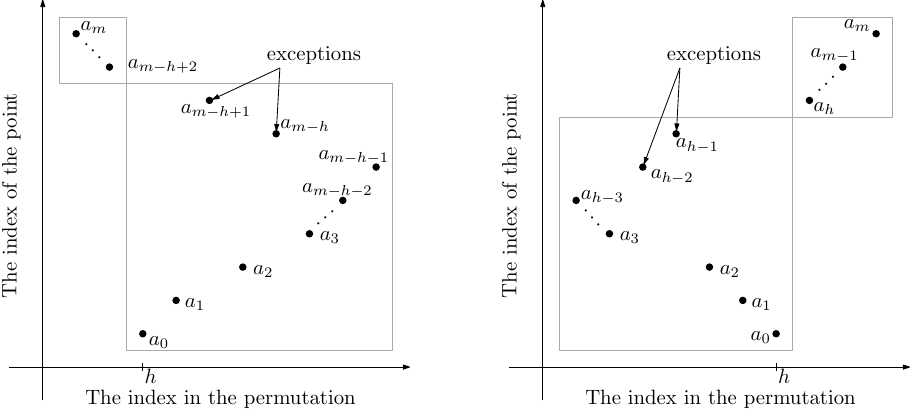}
    \caption{An illustration of permutation $\rho$ from Lemma~\ref{lemma_singlelayerplus}. The figure illustrates what an $X_n$-sweepable permutation of a single layer with an additional point can look like. The permutation is always one of the two types. It can always be split into two parts with indices from disjoint intervals: either the indices decrease in the first part and then increase in the second part with only two exceptions, or they decrease in the first part with only two exceptions and then increase in the second part.}
    \label{fig:onelayerpermutation}
\end{figure}

\begin{lemma}\label{lemma_singlelayer}
    Let $\rho$ be an $X_n$-sweepable permutation of $L'_r$. Let $h$ be the position of $a_1$ in $\rho$; that is, $h$ is the integer such that $a_1=\rho(h)$. Then the permutation $\rho$ satisfies one of the following conditions:
    \begin{enumerate}
        \item[{\rm 1)}] $h<m$ and $\rho$ is a permutation $a_ma_{m-1}\dots a_{m-h+2}a_1K$ where $K$ contains the subsequence $a_2a_3\dots a_{m-h-1}$. The remaining two points, $a_{m-h}$ and $a_{m-h+1}$ (if $h=m-1$, just the point $a_2$), can be in any place in $K$.
        
        \item[{\rm 2)}] $h>1$ and $\rho$ is a permutation $La_1a_{h+1}a_{h+2}\dots a_{m}$, where $L$ contains the subsequence $a_{h-3}a_{h-4}\dots a_{2}$. The remaining two points, $a_{h-1}$ and $a_{h}$ (if $h=2$, just the point $a_1$), can be in any place in $L$.
    \end{enumerate}
\end{lemma}

See Figure~\ref{fig:onelayerpermutation} for a visual representation.

In the rest of the section, we prove Lemma~\ref{lemma_singlelayerplus}. The proof of Lemma~\ref{lemma_singlelayer} is trivial if $m=3$. If $m>3$, the proof of Lemma~\ref{lemma_singlelayer} follows from the proof of Lemma~\ref{lemma_singlelayerplus} by setting $m \leftarrow m-1$ and replacing the points as follows: $a_0\leftarrow a_1, \dots, a_{m-1}\leftarrow a_m$.  

We now prove Lemma~\ref{lemma_singlelayerplus}.
Let $\rho$ be an $X_n$-sweepable permutation of $L'_r \cup \{a_0\}$. 

We adapt the standard terminology for permutation containment to our permutation~$\rho$: Let $\sigma\colon [4]\rightarrow [4]$ be a permutation of $\{1,2,3,4\}$. We say that $\rho$ \emph{contains} the pattern $\sigma$ if there exist integers $i_1, i_2, i_3, i_4$ such that $a_{i_1}a_{i_2}a_{i_3}a_{i_4}$ is a subsequence of $\rho$ and for every $k,l \in \{1,2,3,4\}$ we have $i_k < i_l$ if and only if $\sigma(k) < \sigma(l)$. In this case, we also say that $a_{i_1}a_{i_2}a_{i_3}a_{i_4}$ \emph{forms} the pattern $\sigma$. We say that $\rho$ \emph{avoids} the pattern $\sigma$ if it does not contain the pattern $\sigma$.

Let $h$ be the integer such that $a_0=\rho(h)$.
We begin with two propositions showing that $\rho$ avoids certain patterns.

\begin{proposition}\label{prop_forbidensub1}
    The permutation $\rho$ contains none of the following patterns:
    \begin{multicols}{3}
    \begin{enumerate}
        \item[\rm 1)] $2143$
        \item[\rm 2)] $3412$
        \item[\rm 3)] $1324$
        \item[\rm 4)] $4231$
        \item[\rm 5)] $1342$
        \item[\rm 6)] $2431$
        \item[\rm 7)] $3124$
        \item[\rm 8)] $4213$
        \item[\rm 9)] $3142$
        \item[\rm 10)] $2413$.
    \end{enumerate}
    \end{multicols}
\end{proposition}

\begin{figure}
    \centering
    \includegraphics[]{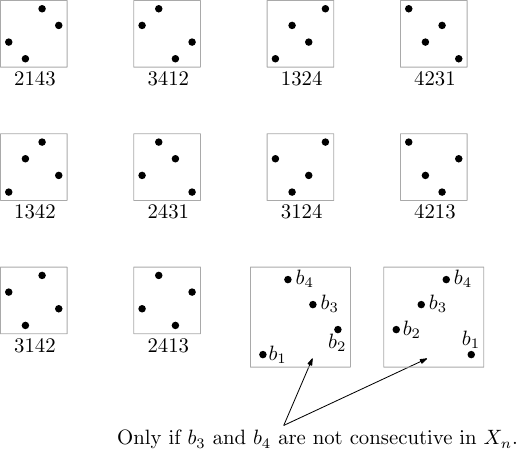}
    \caption{An illustration of forbidden patterns/subsequences from Propositions~\ref{prop_forbidensub1} and~\ref{prop_forbidensub2} of any $X_n$-sweepable permutation of a single layer with an additional point.}
    \label{fig:Forbidensubseqeunces1}
\end{figure}

See Figure~\ref{fig:Forbidensubseqeunces1} for an illustration of these forbidden patterns.

\begin{proof}
    Let $b_1b_2b_3b_4$ be a subsequence of $a_0a_1a_2\dots a_m$. By Proposition~\ref{prop_convexlayer}, $a_0a_1a_2\dots a_m$ is a convex polygon. By condition 4) of Proposition \ref{prop_sweeping}, the set $\{b_1, b_3\}$ cannot appear before the set $\{b_2, b_4\}$ in $\rho$, and vice versa. Therefore, $\rho$ avoids the last eight patterns.  

    Assume $a_1, a_2, \dots, a_m$ are from an odd layer $L'_{r}$ of $X_n$. The case when they are from an even layer is analogous. By Proposition~\ref{prop_convexlayer}, the points $b_1, b_2, b_3, b_4$ lie in this order on the graph of an increasing convex function. Thus, the rays $b_1b_2$ and $b_4b_3$ cross. By Proposition~\ref{prop_point-line}, the last point $a_{r+1,t}$ from the even layer $L'_{r+1}$ lies below the lines $b_1b_2$ and $b_4b_3$, and so $a_{r+1,t}$ lies in the wedge formed by the rays $b_1b_2$ and $b_4b_3$. Thus, $a_{r+1,t}$ blocks the polygon $b_1b_2b_3b_4$. Hence, by Lemma~\ref{lemma_blocking_conf}, neither of the two remaining subsequences $b_2b_1b_4b_3$ and $b_3b_4b_1b_2$ can be a subsequence of $\rho$. Therefore, $\rho$ avoids the first two patterns.
\end{proof}

\begin{proposition}\label{prop_forbidensub2}
    Let $b_1b_2b_3b_4$ be a subsequence of $a_0a_1a_2\dots a_m$ such that $b_3$ and $b_4$ are not consecutive points in any layer of $X_n$. Then $\rho$ contains none of the following sequences as subsequences:
    \begin{enumerate}
    \item[\rm 11)] $b_1b_4b_3b_2$,
    \item[\rm 12)] $b_2b_3b_4b_1$.
\end{enumerate}
\end{proposition}

See Figure~\ref{fig:Forbidensubseqeunces1} for an illustration of the forbidden subsequences.

\begin{proof}
    The proof is very similar to the last part of the previous proof. Assume that $a_1, a_2, \dots, a_m$ are from an odd layer of $X_n$. The case when they are from an even layer is analogous. By Proposition~\ref{prop_convexlayer}, the points $b_1, b_2, b_3, b_4$ lie in this order on the graph of an increasing convex function. By Proposition~\ref{prop_line_slopes}, we have $\slope{b_4b_1}>\slope{b_3b_2}$. Thus, the rays $b_4b_1$ and $b_3b_2$ cross. 
    
    The point $b_3$ coincides with $a_{r,\varphi_r(i)}$ for some $i$. Similarly, the point $b_4$ coincides with $a_{r,\varphi_r(j)}$ for some $j$ with $j>i$. Furthermore, since $b_3$ and $b_4$ are not consecutive points, we have $j>i+1$. By Observation~\ref{obs_everyotherpoint}, at least one of the points $a_{r+1,\varphi_r(i)}$ and $a_{r+1,\varphi_r(i+1)}$ is in $X_n$. By Proposition~\ref{prop_point-line}, both points lie in the wedge formed by the rays $b_4b_1$ and $b_3b_2$. Therefore, there exists a point in $X_n$ that blocks the polygon $b_4b_1b_2b_3$. Hence, by Lemma~\ref{lemma_blocking_conf}, the two subsequences $b_1b_4b_3b_2$ and $b_2b_3b_4b_1$ cannot be subsequences of $\rho$.
\end{proof}

We are ready to prove Lemma~\ref{lemma_singlelayerplus} using Proposition~\ref{prop_forbidensub1} and~\ref{prop_forbidensub2}. Using the the result of Albert, Atkinson and Brignall~\cite[Theorem~1]{AAB07_permutation}, we could conclude that there are at most polynomially many $X_n$-sweepable permutations of $L'_r \cup \{a_0\}$. In particular, we could use the $10$ forbidden patterns from Proposition~\ref{prop_forbidensub1}, together with two more $5$-element patterns $15432$ and $23451$, forbidden by Proposition~\ref{prop_forbidensub2}, to form a set of forbidden patterns with nonempty intersection with each of the $10$ families in~\cite[Theorem~1]{AAB07_permutation}. However, our Lemma~\ref{lemma_singlelayerplus} gives a more precise characterization.

\begin{proof}[Proof of Lemma~\ref{lemma_singlelayerplus}]

We are ready to complete the proof of Lemma~\ref{lemma_singlelayerplus}. The permutation~$\rho$ has the form $Ma_0N$, where $M$ has size $h-1$ and $N$ has size $m-h+1$. 
        
We first prove that there exists no triple of points in $M$ and $N$ such that the point with the middle index is in one of the parts $M$ and $N$ and the remaining two points are in the other part. First, suppose for contradiction there are three integers $i,j,k$ such that $i<j<k$ and $ a_j \in M$ and $a_i, a_k \in N$. 
Thus, $\rho$ contains a subsequence $a_ja_0a_ia_k$ or $a_ja_0a_ka_i$. But that is not possible because $a_ja_0a_ia_k$ and $a_ja_0a_ka_i$ form the patterns 3124 and 3142, respectively, which $\rho$ avoids by Proposition~\ref{prop_forbidensub1}. Similarly, suppose for contradiction there are three integers $i,j,k$ such that $i<j<k$ and $ a_i, a_k \in M$ and $a_j \in N$. Thus, $\rho$ contains a subsequence $a_ia_ka_0a_j$ or $a_ka_ia_0a_j$. But that is not possible because they form the patterns 4213 and 2413, respectively, which $\rho$ avoids by Proposition~\ref{prop_forbidensub1}. Thus, either $M$ is a permutation of $\{a_1, \dots, a_{h-1}\}$ and $N$ is a permutation of $\{a_{h}, \dots, a_m\}$, or $M$ is a permutation of $\{a_{m}, \dots, a_{m-h+2}\}$ and $N$ is a permutation of $\{a_{1}, \dots, a_{m-h+1}\}$. Furthermore, we can assume that $h>1$ in the first case and $h<m+1$ in the second case.

First, we assume that $h>1$, $M$ is a permutation of $\{a_1, \dots, a_{h-1}\}$, and $N$ is a permutation of $\{a_{h}, \dots, a_m\}$. We first observe that $N$ is the sequence $a_{h} \dots, a_m$. For contradiction, assume that $a_ja_i$ is a subsequence of $N$ with $i<j$. Since $\rho$ avoids the pattern 2143 by Proposition~\ref{prop_forbidensub1}, the sequence $a_1a_0a_ja_i$ is not a subsequence of $\rho$, a contradiction. Therefore, $N$ is the sequence $a_{h} \dots a_m$. If $h<4$, then $M$ has at most three elements, so $\rho$ satisfies condition $2)$ of the lemma, and we are done. Thus, we can assume that $h>3$. Now, we observe that $a_{h-3}, \dots, a_1$ is a subsequence of $M$. For contradiction, assume that $a_ia_j$ is a subsequence of $M$ with $0<i<j<h-2$. Then either $a_ia_ja_{h-1}a_0$, $a_ia_{h-1}a_ja_0$, or $a_{h-1}a_ia_ja_0$ is a subsequence of $\rho$. Proposition~\ref{prop_forbidensub2} rules out the first case. The other two cases are ruled out by Proposition~\ref{prop_forbidensub1} because $a_ia_{h-1}a_ja_0$ and $a_{h-1}a_ia_ja_0$ form the patterns 2431 and 4231, respectively. Therefore, $a_{h-3}, \dots, a_1$ is a subsequence of $M$. Hence, $\rho$ satisfies condition $2)$ of the lemma, and we are done.
        
Second, we assume that $h<m+1$, $M$ is a permutation of $\{a_{m}, \dots, a_{m-h+2}\}$, and $N$ is a permutation of $\{a_{1}, \dots, a_{m-h+1}\}$. We first observe that $M$ is the sequence $a_{m} \dots a_{m-h+2}$. For contradiction, assume that $a_ia_j$ is a subsequence of $M$ with $i<j$. Since $\rho$ avoids the pattern 3412 by Proposition~\ref{prop_forbidensub1}, the sequence $a_ia_ja_0a_{1}$ is not a subsequence of $\rho$, a contradiction. Therefore, $M$ is the sequence $a_{m} \dots a_{m-h+2}$. If $h>m-3$, then $N$ has at most three elements, so $\rho$ satisfies condition $1)$ of the lemma, and we are done. Thus, we can assume that $h<m-2$. We now observe that $a_1 \dots a_{m-h-1}$ is a subsequence of $N$. For contradiction, assume that $a_ia_j$ is a subsequence of $N$ with $m-h>i>j>0$. Then either $a_0a_{m-h+1}a_ia_j$, $a_0a_ia_{m-h+1}a_j$, or $a_0a_ia_ja_{m-h+1}$ is a subsequence of $\rho$. Proposition~\ref{prop_forbidensub2} rules out the first case. The other two cases are ruled out by Proposition~\ref{prop_forbidensub1} because $a_0a_ia_{m-h+1}a_j$ and $a_0a_ia_ja_{m-h+1}$ form the patterns 1342 and 1324, respectively. Therefore, $a_1 \dots a_{m-h-1}$ is a subsequence of $N$. Hence, $\rho$ satisfies condition $1)$ of the lemma. This concludes the proof of Lemma~\ref{lemma_singlelayerplus}.
\end{proof}

We immediately get the following corollary.
\begin{corollary}\label{cor_numberinalayer}
    At most $2m^3$ permutations of $L'_r \cup \{a_0\}$ are $X_n$-sweepable.
\end{corollary}

\begin{proof}
    Lemma~\ref{lemma_singlelayerplus} gives two possible restrictions on $\rho$. In the first case, $\rho$ is fully determined by the positions of the points $a_0$, $a_{m-h}$, and $a_{m-h+1}$, so there are at most $(m+1)m(m-1) \le m^3$ choices. In the second case, $\rho$ is fully determined by the positions of the points $a_0$, $a_{h-2}$, and $a_{h-1}$, so there are at most $(m+1)m(m-1) \le m^3$ choices. In total, there are at most $2m^3$ distinct permutations.
\end{proof}

\subsection{Sweeping sequence of multiple layers}
In the previous subsection, we derived conditions that any $X_n$-sweepable permutation of points in a single layer must satisfy. Crucially, we proved these conditions not only for points in one layer but also for points in one layer together with any point from a previous layer. This allows us to derive conditions for the entire point set and to restrict the number of sweeping sequences of $X_n$. 

\begin{proof}[Proof of Theorem~\ref{theorem_hlavni}]
    We prove that for every $n'$, there is a set $Y$ of $n'$ points in general position in the plane with at most $2^{O(\log^2 n')}$ shelling sequences. For $n'\le 4$, the statement is trivial. For $n'>4$, we set $n=n'-4$ and prove that the set $X_n$ with $n+1$ points has at most $2^{3\log_2^2(n) + O(\log (n))}$ sweeping sequences. Let $Y$ be the set $X_n$ together with three new points such that $Y$ has a triangular convex hull. Since we added three points, the new set $Y$ has at most $(n')^3\cdot 2^{3\log_2^2(n) + O(\log (n))}$ sweeping sequences, which is at most $2^{3\log_2^2(n') + O(\log (n'))}$ sweeping sequences. By Proposition~\ref{prop_triangular}, $Y$ also has at most $2^{3\log_2^2(n') + O(\log (n'))}$ shelling sequences.

    As described in the previous section, we take $X_n$ as a subset of $X_{s,t}$ with $s=\lfloor\log_2(n)\rfloor$ and $t = n$. Also recall that each layer $L'_k$ of the point set $X_n$ contains $f_k$ points, and $f_1+\dots+f_k = n$.
    
    We count the number of sweeping sequences of $X_n$ recursively by layers: For each $i$, $1\le i \le s$, let $e_i$ be the number of $X_n$-sweepable permutations of $L'_i \cup \dots \cup L'_1 \cup \{a_{0,0}\}$. By Corollary~\ref{cor_numberinalayer}, we have $e_1 \le 2f_1^3 \le 2n^3$. We prove that $e_k \le n^3e_{k-1}$ for every $k$ with $s \ge k> 1$. We do this by counting the number of possible ways to choose an $X_n$-sweepable permutation $\rho$ of $L'_{k}$, and then counting the number of ways $\rho$ can be merged with an $X_n$-sweepable permutation of $L'_{k-1} \cup \dots \cup L'_1 \cup \{a_{0,0}\}$ into an $X_n$-sweepable permutation of $L'_k \cup \dots \cup L'_1 \cup \{a_{0,0}\}$. If $f_k\le2$, then clearly $e_k \le n^2e_{k-1}$.
    
    Assume $f_k\ge3$ and let $m=f_k$ and $b_1 = a_{k,\varphi_k(1)}$, $\dots$, $b_m= b_{k,\varphi_k(f_k)}$ be the points of the layer $L'_k$. There are $f_k$ ways to choose the position of the point $b_1$ in $\rho$. Let $h$ be the index of this position. The permutation $\rho$ satisfies one of the two conditions in Lemma~\ref{lemma_singlelayer}. We analyze the case where $\rho$ satisfies the first condition; the second case is analogous. Thus, $h<f_k$ and $\rho$ is a permutation $b_mb_{m-1}\dots b_{m-h+2}b_1K$ where $K$ contains the subsequence $b_2b_3\dots b_{m-h-1}$. The remaining two points, $b_{m-h}$ and $b_{m-h+1}$ (if $h=m$, just the point $b_2$), can appear anywhere in $K$. The crucial observation is that for any point $x \in L'_{k-1} \cup \dots \cup L'_1 \cup \{a_{0,0}\}$, when we place $x$ into $\rho$ it must satisfy one of the two conditions in Lemma~\ref{lemma_singlelayerplus} using the notation $a_0=x$ and $a_i = b_i$ for all $i$, $1\le i \le f_k$. 

    \begin{figure}
    \centering
    \includegraphics[]{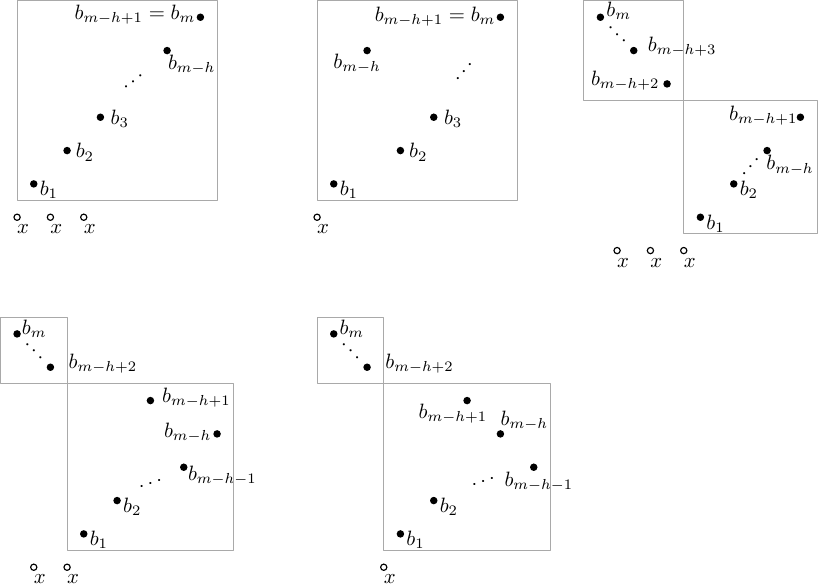}
    \caption{Case analysis from the proof of Theorem~\ref{theorem_hlavni}. In all the cases, an $X_n$-sweepable permutation of a single layer can be extended by any point $x$ from a previous layer in at most three ways, as illustrated by the different possible positions of the point $x$ in the picture.}
    \label{fig:onelayerpermutationextension}
\end{figure}

    We further split the analysis by the value of $h$ and by the positions of $b_{m-h}$ and $b_{m-h+1}$ (see Figure~\ref{fig:onelayerpermutationextension} for an illustration of all the cases):
    \begin{itemize}
        \item $h=1$ and $K=b_2b_3\dots b_{m-h+1}$.\\
        We cannot place $x$ anywhere after $b_3$; otherwise, the conditions in Lemma~\ref{lemma_singlelayerplus} could not be satisfied. Thus, every point of $L'_{k-1} \cup \dots \cup L'_1 \cup \{a_{0,0}\}$ must be placed in one of exactly three possible positions in $\rho$ to form an $X_n$-sweepable permutation of $L'_k \cup \dots \cup L'_1 \cup \{a_{0,0}\}$. Clearly, there are at most $n^2$ ways to do this for every $X_n$-sweepable permutation of $L'_{k-1} \cup \dots \cup L'_1 \cup \{a_{0,0}\}$.

        \item $h=1$ and $K$ is not $b_2b_3\dots b_{m-h+1}$.\\
        There are at most $n^2$ such cases; the points $b_{m-h}$ and $b_{m-h+1}$ can be anywhere in $K$.\\
        We must place $x$ at the very first position of $\rho$; otherwise, the conditions in Lemma~\ref{lemma_singlelayerplus} could not be satisfied. Thus, $\rho$ can be extended in only one way for every $X_n$-sweepable permutation of $L'_{k-1} \cup \dots \cup L'_1 \cup \{a_{0,0}\}$.

        \item $1<h<f_k$ and $K=b_2b_3\dots b_{m-h+1}$.\\
        There are at most $n$ such cases; for each distinct $h$, there is one.\\
        We must place $x$ immediately before $b_1$ or in one of the two positions preceding it. Otherwise, the conditions in Lemma~\ref{lemma_singlelayerplus} could not be satisfied. Therefore, once again, $\rho$ can be extended in $n^2$ ways for every $X_n$-sweepable permutation of $L'_{k-1} \cup \dots \cup L'_1 \cup \{a_{0,0}\}$.

        \item $1<h<f_k$ and $b_2b_3\dots b_{m-h}$ is a subsequence of $K$ and $b_{m-h+1}$ is not at the end of~$K$.\\
        There are at most $n^2$ such cases; for each distinct $h$ and each position of $b_{m-h+1}$, we have one.\\
        We must place $x$ immediately before $b_1$ or exactly one position before it. Otherwise, the conditions in Lemma~\ref{lemma_singlelayerplus} could not be satisfied. Therefore, once again, $\rho$ can be extended in $n$ ways for every $X_n$-sweepable permutation of $L'_{k-1} \cup \dots \cup L'_1 \cup \{a_{0,0}\}$.

        \item $1<h<f_k$ and $b_2b_3\dots b_{m-h}$ is not a subsequence of $K$.\\
        There are at most $n^3$ such cases; for each distinct $h$ and each placement of $b_{m-h}$ and $b_{m-h+1}$, we have one.\\
        We must place $x$ immediately before $b_1$. Otherwise, the conditions in Lemma~\ref{lemma_singlelayerplus} could not be satisfied. Therefore, once again, $\rho$ can be extended in only one way for every $X_n$-sweepable permutation of $L'_{k-1} \cup \dots \cup L'_1 \cup \{a_{0,0}\}$.
    \end{itemize}
    In total, we get that 
    \[
    e_k \le e_{k-1}\cdot n^2 + n^2\cdot e_{k-1}\cdot + n\cdot e_{k-1}\cdot n^2 + n^2\cdot e_{k-1}\cdot n + n^3\cdot e_{k-1}\le 5n^3e_{k-1}.
    \]

    Putting this all together, we see that 
    \[
    e_s \le 5n^3e_{s-1} \le \dots \le (5n^3)^{s-1}e_1 \le (5n^3)^{s}.
    \]
    Since $e_s$, the number of $X_n$-sweepable permutations of $L'_s \cup \dots \cup L'_1 \cup \{a_{0,0}\}$, equals the number of sweeping sequences of $X_n$, we conclude that the number of sweeping sequences of $X_n$ is at most $2^{3\log_2^2(n) + O(\log (n))}$.
\end{proof}

\section{Conclusion and final remarks}

Our construction of the double-jet was inspired by a few previous constructions of point sets with special properties. The first layer $L_1$ of $X_{s,t}$ is basically the set $S_{2,t+1}$ from the construction by Erd\H{o}s and Szereres~\cite{ES60_on_some} of a set with no $3$-cap or $(t+2)$-cup.
The first layer can also be considered as the diagonal of the \emph{stretched grid} introduced by Bukh and Matou\v{s}ek~\cite{BMN11_stair}. The idea of the construction of the stretched grid also inspired our iterative construction of the subsequent layers.
The union $L_1\cup L_2$ of the first two layers is a special case of the vertex set of Villanger's configuration of a family of pairwise ``stabbing'' disjoint segments~\cite[Figure 9]{ACMSU24_families}, first described by Tverberg~\cite[Section 5]{Tve79_separation}.
One of our first unsuccessful constructions was an extension of Villanger's configuration to a rotationally symmetric set of nested triangles, similar to a configuration considered by Aichholzer and Reinhardt~\cite[Figure 6]{AR07_quadratic}. This configuration turned out to have exponentially many sweeping sequences due to a pair of unobstructed mutually separated sets of linear size; see the remark later in this section.

\begin{figure}
    \centering
    \includegraphics[]{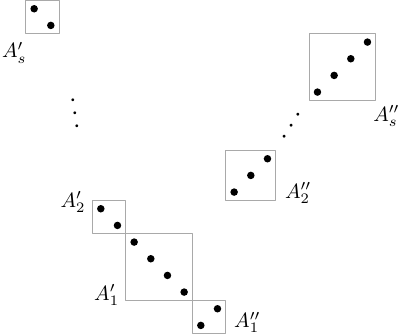}
    \caption{The approximate structure of any sweeping permutation of the points in $X_n$ after deleting all the ``exception'' points. Every pair $A'_i, A''_i$ can be one of the two types illustrated in Figure~\ref{fig:onelayerpermutation} (without the exceptions).}
    \label{fig:alllayerpermutation}
\end{figure}

Our analysis from the proof of Lemma~\ref{lemma_singlelayerplus} and Theorem~\ref{theorem_hlavni} implies the following structure on any sweeping sequence $\rho$ of $X_n$: We can delete $a_{0,0}$ and two points of every layer from $\rho$ and split the sets of the remaining points of each layer $L'_i$ into two sequences $A'_i, A''_i$ so that $\rho = A'_sA'_{s-1}\dots A'_1A''_1A''_2\dots A''_s$ and for every $i$ the indices of points in the sequences $A'_i$ and $ A''_i$ are from disjoint intervals and increasing in one of the sequences and decreasing in the other. See Figure~\ref{fig:alllayerpermutation}. Note that for each layer $L'_k$ we have three free parameters: the positions of the two deleted points and the relative position of the first point $a_{k,\varphi(1)}$. This gives rise to the constant 3 in the final bound $2^{3\log_2^2(n) + O(\log (n))}$.

We know that our analysis of the point set $X_n$ is not complete. Our investigation suggests that the relative positions of the points $a_{k,\varphi(1)}$ in layers $L'_k$ inside a sweeping sequence of $X_n$ are closely related. Hence, we could possibly improve the final upper bound to $2^{2\log_2^2(n) + O(\log (n))}$. Another possible improvement lies in optimizing the selection process of $X_n$ from $X_{s,t}$. By keeping the size of each layer roughly one third of the size of the previous layer, we would obtain roughly $\log_3(n)$ layers but we could have up to three exceptions in each layer instead of two. This would further decrease the constant in the exponent by the factor of $3/2 \cdot \log2/\log3 \sim 0.947$. On the other hand, we have not found 4-tuples of points that would prevent an independent choice of the locations of one exception in each layer, which suggests there are asymptotically at least $2^{\Omega(\log^2(n))}$ sweeping sequences of $X_n$. Since we do not even know whether a construction with only polynomially many sweeping sequences exists, we chose not to optimize the constant in the exponent. 

Regarding the lower bounds on the number of sweeping sequences of a set $P$ of $n$ points, one might generalize the construction of $n^2-n$ sequences obtained by affine projections to \emph{radial orderings} (also called \emph{views}~\cite{KS25_views}) from points outside of the convex hull of $P$, where the sweeping sequence would be generated by rotating a line with one point fixed. While some point sets may have up to $cn^4$ such ``outside views'', there are point sets with only $n^2-n$ outside views, which can be obtained, for example, by adding a large triangle to an arbitrary set of $n-3$ points.

One might also consider the following question: given a set $P$ of $n$ points in the plane in general position, what is the maximum possible number of sweeping sequences of a subset of $P$? It is known that every such $P$ must contain a pair of \emph{mutually avoiding} sets, each of size $\sqrt{n/12}$~\cite{AEGKKPS94_families}. Here a pair of sets $Q_1, Q_2$ is called mutually avoiding if no line determined by a pair of points from $Q_1$ intersects the convex hull of $Q_2$, and vice versa. It is easy to see that the resulting set of $2\sqrt{n/12}$ points has at least $2^{\sqrt{n/12}}$ sweeping sequences, which is much more than the upper bound in Theorem~\ref{theorem_hlavni}. Our set $X_n$ contains a subset $L_1$ that has $2^{\Omega(n)}$ sweeping sequences because $L_1$ is in convex position and contains at least $n/3$ points. We do not have a particular construction where every subset would have only $2^{O(\sqrt{n})}$ sweeping sequences; but perhaps the ``squared Horton set''~\cite{BV04_empty} or even any perturbation of the $\sqrt{n}\times\sqrt{n}$ square grid might be such a candidate.


\bibliographystyle{vlastni}
\bibliography{references_sweeping}

\end{document}